\documentclass[11pt,a4paper]{article}
\usepackage[T1]{fontenc}
\usepackage[utf8]{inputenc}
\usepackage[english]{babel}
\usepackage{lmodern}
\usepackage[hmargin=20mm,top=20mm,bottom=20mm]{geometry}
\usepackage{amsmath,amssymb,amsthm,booktabs}
\usepackage{enumitem,float}
\usepackage{microtype}
\usepackage{xcolor}
\usepackage[unicode,colorlinks=true,allcolors=blue!80!black]{hyperref}

\hypersetup{
  pdftitle={On pmp-Factorizations of Finite Groups},
  pdfauthor={Mikhail Kabenyuk},
  pdflang={en-US}
}
\newcommand{\F}{\mathbb F}
\newcommand{\GL}{\operatorname{GL}}

\newcommand{\Tr}{\operatorname{Tr}}

\newtheorem{thm}{Theorem}
\newtheorem{lem}{Lemma}
\newtheorem{prop}{Proposition}
\newtheorem*{conj}{Conjecture}
\newtheorem{problem}{Problem}

\theoremstyle{remark}
\newtheorem{remark}{\textbf{Remark}}

\newcommand{\GAP}{\textsf{GAP}}
\newcommand{\topic}[1]{\par\medskip\noindent\textbf{#1}\enspace}
\title{On $pmp$-factorizations of finite groups}
\author{Mikhail Kabenyuk}
\date{}
\begin{document}
\maketitle

\begin{abstract}
It is known that $A_4$ has no $(2,3,2)$-factorization.
We construct two Frobenius groups of orders $351$ and $3875$ that
admit no factorizations of types $(3,39,3)$ and $(5,155,5)$,
respectively. Thus neither group is $3$-factorizable.
We also prove that every group of order $n<351$ with $9\mid n$
admits a factorization of type $(3,n/9,3)$.

We conjecture that for every prime $p$ there exist an integer $m>1$
and a group of order $p^2m$ with no $(p,m,p)$-factorization.
\end{abstract}

\medskip
{\small

\par}

\section{Introduction}\label{sec:intro}

Let $A_1,\ldots,A_k$ be nonempty subsets of a finite group $G$.
A product $G=A_1\cdots A_k$ is called an \emph{exact factorization}
(or an \emph{exact product}) if every element of $G$ has a unique
representation as $a_1\cdots a_k$ with $a_i\in A_i$.
If $|A_1|\cdots|A_k|=|G|$, then the equality $G=A_1\cdots A_k$
already implies exactness.
A \emph{factorization of type} $(a_1,\ldots,a_k)$ is an exact
factorization in which $|A_i|=a_i$ for each $i$.

In Problem~19.35 of the \emph{Kourovka Notebook}~\cite{Kourovka},
Hooshmand asked whether a finite group of order $n$ admits a
factorization of type $(a_1,\ldots,a_k)$ for every ordered factorization
$n=a_1\cdots a_k$. In~\cite{Hooshmand} he
answered this question affirmatively for finite supersolvable groups
and arbitrary $k$ (see also~\cite{Kabenyuk}).

A group $G$ of order $n$ is called \emph{$3$-factorizable} if it admits
a factorization of type $(a,b,c)$ for every ordered factorization
$n=abc$ into three integers greater than one.
For three factors, the group $A_4$ gives a negative answer to
Hooshmand's question, since it admits no factorization of type
$(2,3,2)$~\cite{Banakh,Bergman}.

It was shown in~\cite{Kabenyuk} that a group $G$ of order $4m$ admits
no factorization of type $(2,m,2)$ if a Sylow $2$-subgroup of $G$ is
elementary abelian and all involutions of $G$ are conjugate.
The same paper lists all eight groups of order at most $100$ that
are not $3$-factorizable. The simple groups of orders $168$ and $360$
admit exact factorizations of every prescribed type and hence are
$3$-factorizable~\cite{Kabenyuk168}.

Let $p$ be a prime. We study factorizations of finite groups of order
$n=p^2m$ into three factors of sizes $p,m,p$, in that order. We call
these \emph{$pmp$-factorizations} and refer to the first and third
factors as the \emph{outer factors}.

The question of whether such a factorization exists was raised
in~\cite[\S~8]{Kabenyuk} for three specific groups corresponding to
$p=5,7,11$. In each group the Sylow $p$-subgroup is normal and elementary
abelian of order $p^2$.

For each $p\in\{3,5\}$ we construct a group that admits no factorization
of type $(p,m,p)$. In both examples the Sylow $p$-subgroup is again
normal and elementary abelian, this time of order $p^3$.

Let $F$ be a finite field, let $V=(F,+)$, and let $T=\langle t\rangle$
be a subgroup of $F^\times$ of order $d$. Consider the affine group
$G(F,T)=V\rtimes T$, where $T$ acts on $V$ by multiplication in $F$.
This group has order $|F|d$. Writing $(v,t^i)$ as $(v,i)$, where
$i\in\mathbb Z/d\mathbb Z$, we obtain the multiplication rule
\begin{equation}\label{eq:affine}
  (v,i)(w,j)=(v+t^iw,\;i+j).
\end{equation}
Our main theorem identifies the two groups and establishes
minimality for $p=3$.

\begin{thm}\label{thm:main}
Let $F$ be a finite field and $T\le F^\times$.
\begin{enumerate}[
  label=\arabic*.,
  beginpenalty=10000,
  midpenalty=10000,
  font=\upshape,
  leftmargin=*,
  labelindent=0pt,
  labelsep=0.5em,
  nosep
]
\item If $F=\F_{27}$ and $|T|=13$, then the group $G(F,T)$ of order
$351$ admits no factorization of type $(3,39,3)$. Moreover, every
group of order $n<351$ with $9\mid n$ admits a factorization of type
$(3,n/9,3)$.

\item If $F=\F_{125}$ and $|T|=31$, then the group $G(F,T)$ of order
$3875$ admits no factorization of type $(5,155,5)$.
\end{enumerate}
\end{thm}

In each of these groups, the complement $T$ acts transitively on
the one-dimensional subspaces of $V$. To rule out a factorization of
type $(p,m,p)$, it suffices to show that each of its outer factors
lies in a single coset of $V$. We could then translate both factors
into $V$, contrary to Proposition~\ref{prop:orbits} in
Section~\ref{sec:lines}.
Lemmas~\ref{lem:triples} and~\ref{lem:five} establish the required
property of the outer factors. The three \GAP~4 programs used in their proofs
accompany the paper as separate files. The file \texttt{README.txt}
contains instructions for running the programs and the expected output.

We prove the theorem in Section~\ref{sec:proof-main}.
In Section~\ref{sec:Problems} we discuss, in particular, the case $p=7$
and the question for groups with a Sylow $p$-subgroup of order $p^2$.
We also state a conjecture for arbitrary primes $p$.

\section{Orbits on lines}\label{sec:lines}

Let $V$ be a vector space over $\F_p$. A sum $Y_1+\cdots+Y_k$ of
subsets of the additive group of $V$ is called \emph{exact} if every
element of the sum has a unique representation as $y_1+\cdots+y_k$
with $y_i\in Y_i$. For brevity we write $Y_1\oplus\cdots\oplus Y_k$
for an exact sum, even when the $Y_i$ are not subspaces of $V$.
For $s\in\F_p$ and $D\subseteq V$, we write $sD=\{sd:d\in D\}$.
By a \emph{line} in $V$ we mean a one-dimensional linear subspace.

\begin{lem}\label{lem:prime-roots}
Let $p$ be a prime and let $z_1,\ldots,z_p$ be complex $p$th roots of
unity. Then $z_1+\cdots+z_p=0$ if and only if $z_1,\ldots,z_p$ are
pairwise distinct.
\end{lem}

\begin{proof}
Let $\zeta$ be a primitive $p$th root of unity and let $a_j$ be the
number of occurrences of $\zeta^j$ among $z_1,\ldots,z_p$.
Then $\sum_{j=0}^{p-1}a_j=p$. If $z_1+\cdots+z_p=0$, the polynomial
$f(X)=\sum_{j=0}^{p-1}a_jX^j$ vanishes at $X=\zeta$.
Thus $f$ is divisible by the minimal polynomial of $\zeta$ over
$\mathbb Q$, namely $\Phi_p(X)=1+X+\cdots+X^{p-1}$.
Since $f$ is nonzero and $\deg f\le p-1=\deg\Phi_p$, we have
$f=c\,\Phi_p$ for some $c\in\mathbb Q$. Comparing coefficients gives
$a_0=\cdots=a_{p-1}=c$, and $\sum_{j=0}^{p-1}a_j=p$ yields $c=1$.
Thus each root occurs exactly once.

Conversely, if $z_1,\ldots,z_p$ are pairwise distinct, their sum is
$1+\zeta+\cdots+\zeta^{p-1}=\Phi_p(\zeta)=0$.
\end{proof}

\begin{lem}\label{lem:dilation}
Let $V$ be a finite-dimensional vector space over $\F_p$, where $p$
is prime. For subsets $Y,D\subseteq V$ with $|D|=p$, the following
conditions are equivalent.
\begin{enumerate}
\item[\textup{(i)}] $V=Y\oplus D$.
\item[\textup{(ii)}] For every $0\ne u\in D-D$, the set $Y$ is a
complete set of coset representatives for $\F_p u$ in $V$, that is,
$V=Y\oplus\F_p u$.
\item[\textup{(iii)}] $V=Y\oplus sD$ for every $s\in\F_p^\times$.
\end{enumerate}
\end{lem}

\begin{proof}
We first prove that \textup{(i)} implies \textup{(ii)}.
Let $u=d_1-d_2\ne0$, where $d_1,d_2\in D$, and put $H=\F_p u$.
Consider any nontrivial linear character
$\chi\colon V\to\mathbb C^\times$ such that $H\subseteq\ker\chi$,
that is, $\chi(h)=1$ for every $h\in H$. By \textup{(i)}, every
$v\in V$ can be written uniquely as $y+d$ with $y\in Y$ and $d\in D$.
Since $\chi(y+d)=\chi(y)\chi(d)$, we obtain
\begin{equation}\label{characters}
  \sum_{v\in V}\chi(v)
  =\sum_{y\in Y}\sum_{d\in D}\chi(y+d)
  =
  \left(\sum_{y\in Y}\chi(y)\right)
  \left(\sum_{d\in D}\chi(d)\right).
\end{equation}
Denote the sum on the left by $S$ and choose $a\in V$ with $\chi(a)\ne1$.
Translation by $a$ permutes the elements of $V$, so
$S=\sum_{v\in V}\chi(v+a)=\chi(a)S$ and hence $S=0$.

For each $d\in D$ we have $\chi(d)^p=\chi(pd)=\chi(0)=1$.
The second factor on the right of~\eqref{characters} is a sum of $p$
such roots of unity. Two of them coincide, since
$d_1-d_2\in H\subseteq\ker\chi$ implies $\chi(d_1)=\chi(d_2)$.
By Lemma~\ref{lem:prime-roots}, this factor is nonzero.

Thus $\sum_{y\in Y}\chi(y)=0$ for every nontrivial character $\chi$
of $V$ that is trivial on $H$.

For each coset $C\in V/H$, put $f(C)=|Y\cap C|$.
Let $\psi$ be any nontrivial character of $V/H$. Then
$\chi(v)=\psi(v+H)$ defines a nontrivial character of $V$ that
is trivial on $H$. Grouping the elements of $Y$ by coset, we obtain
\[
  \sum_{C\in V/H}f(C)\psi(C)=\sum_{y\in Y}\chi(y)=0.
\]
Since $f$ is real-valued, taking complex conjugates gives
$\sum_{C\in V/H}f(C)\overline{\psi(C)}=0$. Thus $f$ is orthogonal
to every nontrivial character of $V/H$. The characters of $V/H$ form
an orthogonal basis, so $f$ is a scalar multiple of the trivial
character. Hence $f(C)=c$ for all $C\in V/H$, and
\[
  c\,|V/H|=\sum_{C\in V/H}f(C)=|Y|.
\]
By \textup{(i)}, $|Y|=|V|/p=|V/H|$, whence $c=1$.
This proves \textup{(ii)}.

Now assume \textup{(ii)} and let $s\in\F_p^\times$.
If $y+sd=y'+sd'$ with $d\ne d'$, then $y$ and $y'$ are distinct
elements of $Y$ in the same coset of $\F_p(d-d')$, which is impossible.
Hence $d=d'$ and $y=y'$. By \textup{(ii)}, $|Y|=|V|/p$, so the
$|Y|p=|V|$ sums are all distinct and exhaust $V$.
This proves \textup{(iii)}.

Taking $s=1$ in \textup{(iii)} gives \textup{(i)}.
\end{proof}

\begin{remark}
Lemma~\ref{lem:dilation} holds for every prime $p$. For $p=3$ and
$p=5$, however, the implication \textup{(i)}$\Rightarrow$\textup{(ii)}
has a much simpler proof. Fix $0\ne u\in D-D$.
The exactness of $Y+D$ implies that $\pm u\notin Y-Y$.
For $p=3$, these are all the nonzero elements of $\F_p u$.

For $p=5$, to prove that $V=Y\oplus\F_5u$, it suffices to show
that neither $2u$ nor $-2u$ belongs to $Y-Y$. To this end we prove
that $V=Y\oplus 2D$. Each $v\in V$ has exactly five representations
$v=y+d_1+d_2$ with $y\in Y$ and $d_1,d_2\in D$, since each choice
of $d_2\in D$ uniquely determines the pair $(y,d_1)$.
Interchanging $d_1$ and $d_2$ pairs off the representations with
$d_1\ne d_2$. Since the total number of representations is odd, at
least one has the form $v=y+2d$. Thus $V=Y+2D$, and this sum is
exact by counting. It follows that $\pm2u\notin Y-Y$.

In both cases $(Y-Y)\cap\F_p u=\{0\}$, so each coset of $\F_p u$
contains at most one element of $Y$. Since there are $|V|/p=|Y|$
cosets, each contains exactly one element of $Y$.
\end{remark}

\begin{prop}\label{prop:orbits}
Let $V$ be a finite vector space of dimension at least two over
$\F_p$, let $T\le\GL(V)$, and put $G=V\rtimes T$.
There exists an exact factorization $G=ABC$ with $A,C\subseteq V$ and
$|A|=|C|=p$ if and only if $T$ has more than one orbit on the
lines in $V$.
\end{prop}

\begin{proof}
Let $P$ and $Q$ be lines in distinct $T$-orbits. Since $V$ is abelian,
these subgroups of order $p$ are not conjugate in $G=V\rtimes T$.
Hence $P\cap gQg^{-1}=\{e\}$ for every $g\in G$, and each double
coset $PgQ$ contains exactly $p^2$ elements. Choosing one representative
from each double coset gives an exact factorization $G=PBQ$, where
$B$ is the set of representatives.

Conversely, suppose that $G=ABC$ is an exact factorization with
$A,C\subseteq V$ and $|A|=|C|=p$. For each $h\in T$, put
$B_h=(B\cap Vh)h^{-1}$. Since $V\lhd G$ and $A,C\subseteq V$,
the elements $abc$ and $b$ lie in the same coset of $V$ for all
$a\in A$, $b\in B$, and $c\in C$. Thus the exactness of $G=ABC$
gives the exact product
\[
  Vh=A(B\cap Vh)C=A(B_hh)C.
\]

Write $h(C)=\{h(c):c\in C\}$ for the image of $C$ under $h$.
In the semidirect product $G=V\rtimes T$ we have $hch^{-1}=h(c)$
for every $c\in V$, so $hCh^{-1}=h(C)$. Multiplying the equality
for $Vh$ on the right by $h^{-1}$ and using additive notation in $V$,
we obtain the exact sum
\[
  V=A\oplus B_h\oplus h(C).
\]

Choose nonzero elements $u\in A-A$ and $w\in C-C$, and put
$P=\F_p u$ and $Q=\F_p w$. Apply Lemma~\ref{lem:dilation} first to
$A$ with complement $B_h\oplus h(C)$ and then to $h(C)$ with
complement $P\oplus B_h$. Since $h(w)\in h(C)-h(C)$, for every
$h\in T$ we obtain
\begin{equation}\label{eq:P_Bh_hQ}
  V=P\oplus B_h\oplus h(Q).
\end{equation}
If $T$ were transitive on the lines, there would be an $h\in T$
with $h(Q)=P$. By~\eqref{eq:P_Bh_hQ}, the sum $P+B_h+P$ would then
be exact, which is impossible.
\end{proof}

\section{Outer factors in the group of order 351}\label{sec:351}

Let $F=\F_{27}$ and $V=(F,+)$, and choose a root $t\in F$ of the
equation $t^3=t+1$. Then $t^9=t-1$ and $t^{13}=t(t+1)(t-1)=1$.
Since $t\ne1$, the subgroup $T=\langle t\rangle$ has order $13$.
Put $G=G(F,T)$. In the notation of~\eqref{eq:affine}, we have
$d=13$ and $e=(0,0)$, and we identify $T$ with the subgroup
$\{(0,k):k\in\mathbb Z/13\mathbb Z\}$.
The group $T$ acts transitively on the one-dimensional subspaces
of $V$. Indeed, $F^\times=T\sqcup(-T)$, so each such subspace has
the form $s\F_3$ for some $s\in T$.
We call the second coordinate $k$ of an element $g=(v,k)$ its
\emph{exponent}.

\begin{lem}\label{lem:triples}
Let $D$ be a three-element subset of $G$. There exists an exact
factorization $G=DX$ if and only if $D$ lies in a single coset
of $V$. The same holds for an exact factorization $G=XD$.
\end{lem}

\begin{proof}
It suffices to consider $G=DX$. Indeed, taking inverses in $G=XD$
gives $G=D^{-1}X^{-1}$, and inversion takes each coset of $V$ to
a coset of $V$ since $V\lhd G$.
We shall use the fact that the existence of an exact complement to $D$
is preserved by automorphisms of $G$ and by left and right translations
of $D$. For a right translation this follows from $DX=(Dg)(g^{-1}X)$.

\smallskip\noindent\emph{One coset.}
Choose $d\in D$. Replacing $D$ by $d^{-1}D\subseteq V$ and using
additive notation, we have $D=\{0,u,v\}$. There is a linear functional
$f\colon V\to\F_3$ with $f(u)=1$ and $f(v)=-1$.
If $u,v$ are linearly independent, we can extend them to a basis.
If they are dependent, then $v=-u$ and it suffices to prescribe $f(u)=1$.
Thus $D$ contains exactly one representative of each of the three
cosets of $W=\ker f$ in $V$. This gives the exact factorization
$G=(DW)T=D(WT)$.

\smallskip\noindent\emph{Two cosets.}
Suppose that $G=DX$ is an exact factorization and $D$ meets exactly
two cosets of $V$. By a left translation we may assume that
$D=\{e,a,b\}$, where $a\in V\setminus\{e\}$ and $b\notin V$.
Then $G=X\sqcup aX\sqcup bX$. Since $a$ has order $3$, the equality
$X\cap aX=\varnothing$ implies that $X,aX,a^2X$ are pairwise disjoint.
Their union is $G$ since $3|X|=|G|$. Comparing the two partitions
gives $bX=a^2X$. Hence $sX=X$ for $s=ab$.

Put $H=\langle a\rangle$. Since $s\notin V$, we have $s=(v,i)$,
where $v\in V$ and $t^i$ generates $T$. On $V$, conjugation by $s$
coincides with conjugation by $t^i$. By the transitivity of $T$, the
subgroups $s^kHs^{-k}$ therefore run through all the lines in $V$.
The exact factorization $G=HX$ and the equality $s^kX=X$ give
$G=s^kHX=(s^kHs^{-k})X$. Thus $G=LX$ is exact for every line $L$ in $V$.

But $|X|=117>|G:V|=13$, so there are distinct $x,y\in X$ with
$yx^{-1}\in V$. For the line $L=\langle yx^{-1}\rangle$, the two
representations $y=e\cdot y=(yx^{-1})x$ contradict the exactness of $G=LX$.

\smallskip\noindent\emph{Three cosets.}
Suppose that the elements of $D$ lie in three distinct cosets of $V$.
Multiplying $D$ on the right by $d^{-1}$ for any $d\in D$, we may assume
that $e\in D$. Recall that translations $D\mapsto gDh$ and automorphisms
of $G$ preserve the existence of an exact complement to $D$.

Let $E\subseteq K=\mathbb Z/13\mathbb Z$ be the set of exponents of
the elements of $D$. If the chosen element $d$ has exponent $r$,
then replacing $D$ by $Dd^{-1}$ replaces $E$ by $E-r$.
Moreover, the Frobenius automorphism $(x,k)\mapsto(x^3,3k)$ multiplies
all exponents by $3$. Thus we may replace $E$ by $s(E-r)$, where
$r\in E$ and $s\in\{1,3,9\}$.

Put $R=\{\pm1,\pm3,\pm9\}$. Then $K^\times=R\sqcup 2R$.
If the difference of two exponents belongs to $R$, we can order the
two exponents so that a translation followed by multiplication by
a suitable $s\in\{1,3,9\}$ takes them to $0,1$. This gives a triple
$\{0,1,j\}$. The maps $k\mapsto3k$, $k\mapsto9(k-11)$, and $k\mapsto k-12$
reduce the cases $j=9,11,12$ to $j=3,5,2$, respectively.
It therefore suffices to consider $j=2,3,4,5,6,7,8,10$.

If all nonzero differences belong to $2R=\{2,5,6,7,8,11\}$, we can
similarly reduce two exponents to $0,2$. The third exponent $j$
satisfies $j,j-2\in2R$, so $j=7$ or $j=8$.

We may thus assume that $D=\{e,(u,i),(v,j)\}$, where $(i,j)$ is one
of the ten pairs in Table~\ref{tab:351}. Conjugating by $(c,0)$ with
$c=u/(t^i-1)$ brings $D$ to the form $\{e,(0,i),(w,j)\}$.
If $w=0$, then $D\subseteq T$ and an exact factorization $G=DX$
would give an exact factorization $T=D(X\cap T)$, which is impossible
since $3\nmid13$. If $w\ne0$, the automorphism $(x,k)\mapsto(w^{-1}x,k)$
takes $D$ to
\[
  D_{ij}=\{e,(0,i),(1,j)\}.
\]

Suppose that $G=D_{ij}X$ is an exact factorization. For each $v\in F$,
put $f(v)=|\{k:(v,k)\in X\}|$. Counting the elements $(v,k)$ with
fixed first coordinate $v$ in the three sets $X$, $(0,i)X$, and $(1,j)X$
gives
\[
 f(v)+f(t^{-i}v)+f\bigl(t^{-j}(v-1)\bigr)=13
 \quad(v\in F).
\]
Let $M_{ij}$ be the coefficient matrix of this system.
If $\det M_{ij}\ne0$, the constant solution $f(v)=13/3$ is unique,
contrary to the fact that $f$ is integer-valued.
We computed the determinants in Table~\ref{tab:351} using the program
\texttt{pmp\_351\_dets.g}.

\begin{table}[htbp]
\setlength{\belowcaptionskip}{8pt}
\setlength{\tabcolsep}{8pt}
\renewcommand{\arraystretch}{1.2}
\centering\small
\caption{Determinants of the matrices $M_{ij}$}
\label{tab:351}
\begin{tabular}{@{}l*{10}{r}@{}}
\toprule
$i$           &   1 &   1 &   1 &   1 &   1 &   1 &   1 &   1 & 2 & 2 \\
$j$           &   2 &   3 &   4 &   5 &   6 &   7 &   8 &  10 & 7 & 8 \\
\midrule
$\det M_{ij}$ & 351 & 108 & 729 & 108 & 108 & 513 & 108 & 729 & 0 & 0 \\
\bottomrule
\end{tabular}
\end{table}

\smallskip\noindent\emph{The two remaining pairs.}
Let $j\in\{7,8\}$, $a=(0,2)$, $b=(1,j)$, and $D=D_{2,j}$.
The factorization $G=DX$ is exact if and only if the triples
\[
 D(v,k)=\{(v,k),(t^2v,k+2),(1+t^jv,k+j)\},\quad (v,k)\in X,
\]
form a partition of $G$. We can prescribe two of the triples
in advance. Indeed, $T=\langle a\rangle$ has $27$ right cosets in $G$.
Since $|X|=117>4\cdot27$, some right coset $Tg$ contains at least five
elements of $X$. Mark their positions in the cycle $g,ag,\ldots,a^{12}g$.
Each marked position is followed by an unmarked one, since
$X\cap aX=\varnothing$. If every marked position were followed by two
unmarked ones, the cycle would have at least $5\cdot3=15$ positions,
whereas it has only $13$. Hence $a^2x\in X$ for some $x\in X$.

Multiplying $X$ on the right by $x^{-1}$, we may assume that $e,a^2\in X$.
The partition then contains the triples $D$ and $Da^2=D(0,4)$.
For $j=7,8$, their six elements have pairwise distinct exponents
$0,2,j,4,6,j+4$ and hence lie in distinct cosets of $V$.

With $D$ and $Da^2$ fixed, we must partition the remaining $345$ points
into triples of the form $Dx$ with $x\in G$. At each step let $U$ denote
the set of uncovered points. Initially, $U=G\setminus(D\cup Da^2)$.

Choose a point $g\in U$. One triple in the desired partition must
contain $g$. We consider in turn each triple $Dx$ that contains $g$
and lies entirely in $U$. For each such choice, we continue the search
on $U\setminus Dx$. We add the numbers of partitions obtained in this
way. Each partition is counted exactly once because exactly one of
its triples contains $g$.

If no triple containing $g$ lies entirely in $U$, the current choice
cannot be extended and the count is $0$. If $U$ is empty, the triples
already chosen form a complete partition and the count is $1$.

An exhaustive search with \texttt{pmp\_351\_cover.g} shows that no such
partition exists for either $(2,7)$ or $(2,8)$.
\end{proof}

\section{Outer factors in the group of order 3875}\label{sec:3875}

Let $F=\F_{125}$ and $V=(F,+)$. Let $T=\langle t\rangle$ be the subgroup
of order $31$ in $F^\times$, and put $G=G(F,T)$. In the computations we take
$t=u^4$, where $u\in F$ satisfies $u^3=u+2$. We use the notation
of~\eqref{eq:affine} with exponents taken modulo $31$. An element
$(v,k)\in G$ acts on the affine line over $F$ by
\begin{equation}\label{eq:act_affine}
  (v,k)\colon w\longmapsto v+t^k w.
\end{equation}

\begin{lem}\label{lem:five}
If $G=DX$ is an exact factorization and $|D|=5$, then $D$ is contained
in a single coset of $V$. The same holds for an exact factorization
$G=XD$.
\end{lem}

\begin{proof}
As in Lemma~\ref{lem:triples}, it suffices to consider the left factor.
Suppose, to the contrary, that there is an exact factorization $G=DX$
in which the five-element set $D$ meets at least two cosets of $V$.

By~\eqref{eq:act_affine}, the elements of $G$ that send $0$ to a given
point $w\in F$ are precisely the elements $(w,k)$ with
$k\in\mathbb Z/31\mathbb Z$. Thus there are exactly $31$ such elements.

Let $y_w$ be the number of these elements in $X$. Then
$y_w\in\{0,1,\ldots,31\}$. Define a square matrix $M_D$ of order $125$
whose rows and columns are indexed by the elements of $F$. Its entry
in row $z$ and column $w$ is
\[
  m_{z,w}=|\{d\in D:d(w)=z\}|.
\]

Fix $z\in F$. We count the pairs $(d,x)\in D\times X$ such that
$(dx)(0)=z$. Since the factorization is exact, there are precisely
$31$ such pairs. On the other hand, for a given value $x(0)=w$,
there are $y_w$ choices for $x$ and exactly $m_{z,w}$ choices for $d$,
since we must have $d(w)=z$. Hence
\[
  \sum_{w\in F}m_{z,w}y_w=31 \quad (z\in F).
\]
Writing $y$ for the column vector with entries $y_w$ and $\mathbf{1}$
for the column vector of $125$ ones, we obtain
\begin{equation}\label{eq:bounded}
  M_Dy=31\cdot\mathbf{1},\quad y_w\in\{0,1,\ldots,31\}\quad(w\in F).
\end{equation}

Each row of $M_D$ sums to $5$. Indeed, for a fixed $z$ and each of the
five elements $d\in D$, there is exactly one point $w$ with $d(w)=z$.

\topic{Normalization.}
Write $D=\{(v_i,j_i)\mid 1\le i\le5\}$. We consider only five-element
sets that meet at least two cosets of $V$, so the exponents $j_i$ are
not all equal. The existence of an exact complement is preserved under
automorphisms of $G$ and under the replacement of $D$ by $gDh$,
where $g,h\in G$. Indeed, an exact factorization $G=DX$ gives the
exact factorization $G=(gDh)(h^{-1}X)$.

We first choose the exponents. Multiplying $D$ on the right by
$(0,-j_m)$ subtracts $j_m$ from every exponent, making one of them
zero. The Frobenius automorphism $(v,j)\mapsto(v^5,5j)$ multiplies
the exponents by $5$, and $5^3\equiv1\pmod{31}$.

We enumerate the nondecreasing tuples $0=j_1\le\cdots\le j_5\le30$
with $j_5>0$. For each $m=1,\ldots,5$ and each $s\in\{1,5,25\}$,
we arrange the least nonnegative residues of the five numbers
$s(j_i-j_m)$ modulo $31$ in nondecreasing order. This gives all tuples
in the same orbit that begin with zero. We retain the original tuple
if it is lexicographically least among them. This leaves $3497$
multisets of exponents.

Fix one such multiset and interchange the first nonzero exponent
with the second entry in the tuple. We now have $j_1=0$ and $j_2\ne0$. Multiplying $D$ on the left
by $(a,0)$ and on the right by $(b,0)$ replaces $v_i$ by $a+v_i+t^{j_i}b$.
Since $t^{j_2}\ne1$, we can take
\[
  b=\frac{v_1-v_2}{t^{j_2}-1},\quad a=-v_1-b
\]
so that the first two elements become $e=(0,0)$ and $(0,j_2)$.
We continue to denote the first coordinates of the other three elements
by $v_3,v_4,v_5$.

If $v_3=v_4=v_5=0$, then every element of $D$ fixes $0$, and row $0$
of~\eqref{eq:bounded} gives $5y_0=31$, which has no integer solution.
Otherwise, we can use an automorphism $(v,j)\mapsto(\lambda v,j)$,
$\lambda\in F^\times$, to make the first nonzero coordinate among
$v_3,v_4,v_5$ equal to $1$. Thus we enumerate the triples
\[
  (v_3,v_4,v_5)=(1,x,y),\quad (0,1,x)\quad\text{or}\quad(0,0,1),
  \quad x,y\in F.
\]
We retain only those triples for which the five pairs
$(0,0),(0,j_2),(v_3,j_3),(v_4,j_4),(v_5,j_5)$ are pairwise distinct.
Different normalized records may represent the same set $D$.
The total number of records is $54\,806\,532$.

\topic{The Fourier transform.}
Set $\tau(x)=\Tr_{F/\F_5}(x)=x+x^5+x^{25}$.
Let $\zeta$ be a primitive fifth root of unity.
For each $w\in F$, define a character of the additive group of $F$ by
$$
\chi_w(z)=\zeta^{\tau(wz)},\quad z\in F.
$$
Here we represent the exponent by one of the integers $0, 1, 2, 3, 4$.
For $w\ne0$, the character $\chi_w$ is nontrivial since
$\chi_w(w^{-1})=\zeta^3\ne1$.
Moreover, since $\chi_w/\chi_{w'}=\chi_{w-w'}$, the $125$ characters
are pairwise distinct.

Suppose that the column vector $y$ satisfies~\eqref{eq:bounded}. Set
$$
u_w=\sum_{z\in F}y_z\chi_w(z),\quad w\in F.
$$
Multiplying the equation indexed by $z$ in~\eqref{eq:bounded}
by $\chi_w(z)$ and summing over all $z\in F$, we obtain, for $w\ne0$,
$$
\begin{aligned}
0
&=31\sum_{z\in F}\chi_w(z)\\
&=\sum_{z\in F}\sum_{x\in F}m_{z,x}y_x\chi_w(z)\\
&=\sum_{(v,j)\in D}\sum_{x\in F}y_x\chi_w(v+t^jx).
\end{aligned}
$$
Since
$$
\chi_w(v+t^jx)=\chi_w(v)\chi_{wt^j}(x),
$$
we have
$$
\sum_{(v,j)\in D}\chi_w(v)u_{wt^j}=0.
$$

For each $w\in F$, let $B(w)$ be the square matrix of order $31$
whose rows and columns are indexed by $0,\ldots,30$ and whose
entries are given by
\begin{equation}\label{eq:matrix_B}
 B(w)_{i,k}=
 \sum_{\substack{(v,j)\in D\\ i+j\equiv k\pmod{31}}}
 \chi_w(t^iv).
\end{equation}
For $w\ne0$, replacing $w$ by $wt^i$, $i=0,\ldots,30$, in the equation
for the Fourier coefficients gives the homogeneous system
$$
B(w)
\begin{pmatrix}
u_w\\
u_{wt}\\
\vdots\\
u_{wt^{30}}
\end{pmatrix}=0.
$$

We claim that $B(w)$ is singular for $w\ne0$.
Indeed, if it were invertible, then $u_{wt^i}=0$ for all $i=0,\ldots,30$.
Since the $y_z$ are integers, the automorphism of $\mathbb Q(\zeta)$
that sends $\zeta$ to $\zeta^s$, $s=1,2,3,4$, sends $u_{wt^i}$ to
$u_{swt^i}$. Hence $u_{swt^i}=0$ for all $s=1,2,3,4$ and $i=0,\ldots,30$.
Since $|\F_5^\times|=4$, $|\langle t\rangle|=31$, and $|F^\times|=124$,
we have $F^\times=\F_5^\times\langle t\rangle$.
Thus $u_x=0$ for all $x\ne0$.

The Fourier inversion formula gives
\[
  125y_z=\sum_{x\in F}u_x\chi_x(-z)=u_0
  \quad(z\in F).
\]
Hence all the entries $y_z$ are equal to the same integer $c$.
Since each row of $M_D$ sums to $5$, system~\eqref{eq:bounded}
gives $5c=31$, a contradiction.

Thus, if there is an exact factorization $G=DX$, then $\det B(w)=0$
for all $w\ne0$. In particular, the matrix $B=B(1)$ is singular.

\topic{The determinant test for multisets of exponents.}
Expanding the determinant of $B(w)$ and the products of sums that occur
in the expansion, we obtain terms of the form
$$
\pm\prod_{i=0}^{30}\chi_w(t^ia_i)
=\pm\chi_w\left(\sum_{i=0}^{30}t^ia_i\right),
$$
where each $a_i$ is the first coordinate of an element of $D$.

The signs and the arguments of the characters in these terms are
independent of $w$. Collecting terms with the same argument gives
$$
\det B(w)=\sum_{x\in F}c_x\chi_w(x),
$$
where the $c_x$ are integers independent of $w$.
By character orthogonality,
$$
\sum_{w\in F}\det B(w)
=\sum_{x\in F}c_x\sum_{w\in F}\chi_w(x)=125c_0.
$$
If there is an exact factorization $G=DX$, then $\det B(w)=0$
for $w\ne0$, so
$$
\det B(0)=125c_0.
$$

Let $R$ be the cyclic shift matrix of order $31$ with a single $1$
in each row $i$, in column $i+1$ modulo $31$.
Since $\chi_0(x)=1$ for every $x\in F$, it follows from~\eqref{eq:matrix_B}
that
$$
B(0)=\sum_{(v,j)\in D}R^j.
$$
Thus the matrix $B(0)$ depends only on the exponents of the elements
of $D$. If $\det B(0)$ is not divisible by $125$, an exact factorization
$G=DX$ is impossible for any five-element set $D$ with these exponents.

\topic{The rank test for individual five-element sets.}
For each multiset of exponents satisfying $125\mid\det B(0)$, we
enumerate the normalized five-element sets $D$ and test the corresponding
matrices $B=B(1)$ for invertibility.

Let $r$ be an element of order $5$ in the multiplicative group of
a finite field of characteristic different from $5$. Since $r$ is a
root of the polynomial $1+X+X^2+X^3+X^4$, the substitution
$\zeta\mapsto r$ defines a ring homomorphism from $\mathbb Z[\zeta]$
to this field. If the resulting matrix has rank $31$, then $\det B\ne0$,
ruling out an exact factorization $G=DX$.

For the computations, we choose a prime $q\equiv1\pmod5$ so that
the multiplicative group of $\F_q$ contains elements of order $5$.
Since \GAP{} supports a compact representation of matrices over fields
with at most $256$ elements, we take the largest prime $q\le256$
satisfying this congruence, namely $q=251$.

The element $r=\texttt{Z(251)}^{50}$ has order $5$.
For each five-element set $D$, we compute the ranks of the matrices
obtained from $B$ by the substitutions $\zeta\mapsto r^a$, $a=1,2,3,4$.
If any of these matrices has rank $31$, an exact factorization $G=DX$
is impossible. Otherwise, we test system~\eqref{eq:bounded} for an
integer solution.

\topic{The integrality test.}
Put $K=\mathbb Q(\zeta)$. For any column vector $f=(f_x)_{x\in F}$
over $K$, the Fourier calculation above gives
\[
  \widehat{M_D f}(w)=\sum_{(v,j)\in D}\chi_w(v)\widehat f(wt^j),
  \qquad
  \widehat f(w)=\sum_{x\in F}f_x\chi_w(x).
\]
Since $F^\times=\F_5^\times\times T$, the nonzero frequencies
split into the four orbits $sT$, $s=1,2,3,4$. In the order
$s,st,\ldots,st^{30}$, the block corresponding to $sT$ is $B(s)$.
Thus the Fourier transform
puts $M_D$ into block diagonal form with blocks
\[
  (5),\quad B(1),\quad B(2),\quad B(3),\quad B(4),
\]
where the scalar block $(5)$ corresponds to the frequency $0$.
The automorphism of $K$ sending $\zeta$ to $\zeta^s$ takes
$B(1)$ to $B(s)$, so the four blocks have the same rank.
Since extending scalars from $\mathbb Q$ to $K$ preserves rank,
\[
  \dim_{\mathbb Q}\ker M_D
  =4\bigl(31-\operatorname{rank}_K B(1)\bigr).
\]

For each of the $698$ records remaining after the rank test,
the substitution $\zeta\mapsto r$ gave a matrix of rank $30$.
Thus some minor of order $30$ of $B(1)$ remains nonzero under
this substitution. Hence $\operatorname{rank}_K B(1)\ge 30$,
so $\dim_{\mathbb Q}\ker M_D$ is either $0$ or $4$.

If $y$ satisfies~\eqref{eq:bounded}, then $M_D\mathbf{1}=5\cdot\mathbf{1}$
implies that
\[
  z=5y-31\cdot\mathbf{1}\in\ker M_D.
\]
Write $w_1,\ldots,w_{125}$ for the elements of $F$ in the order
returned by \texttt{AsList(F)} in \GAP. In this order the coordinates
of $z$ are
\[
  z_i=5y_{w_i}-31\in S=\{-31+5k:k=0,1,\ldots,31\}.
\]
Since $0\notin S$, the vector $z$ is nonzero. Thus, if
system~\eqref{eq:bounded} has an admissible solution, then
$\dim_{\mathbb Q}\ker M_D=4$.

In this case, form the $4\times125$ matrix whose rows constitute
a basis of $\ker M_D$ over $\mathbb Q$, and denote its columns
by $a_1,\ldots,a_{125}$. Any five columns are linearly dependent.
For convenience we use only consecutive sets of five columns.
For each $i=1,\ldots,121$, we compute a basis for the space of
relations
\[
  c_1a_i+c_2a_{i+1}+\cdots+c_5a_{i+4}=0.
\]
After clearing denominators, each such relation gives an equation
\[
  c_1z_i+c_2z_{i+1}+\cdots+c_5z_{i+4}=0
\]
that holds for every vector in $\ker M_D$, since it holds for
each basis vector. If all five coordinates belong to $S$, then
\[
  (c_1S+c_2S)\cap(-c_3S-c_4S-c_5S)\ne\varnothing.
\]
An empty intersection for even one relation rules out an admissible
solution of~\eqref{eq:bounded}.

\begin{table}[H]
\centering
\small
\setlength{\belowcaptionskip}{8pt}
\setlength{\tabcolsep}{8pt}
\renewcommand{\arraystretch}{1.2}

\caption{Tests on normalized records for five-element sets in the group of order $3875$}
\label{tab:3875}

\begin{tabular}{@{}crrrr@{}}
\toprule
Cosets of $V$ & Exponent multisets & Normalized records &
\texttt{boxTest} & Unresolved \\
\midrule
2 &   20 &    302\,580 &   0 & 0 \\
3 &  290 &  4\,476\,875 &  48 & 0 \\
4 & 1360 & 21\,250\,000 & 312 & 0 \\
5 & 1827 & 28\,777\,077 & 338 & 0 \\
\midrule
Total & 3497 & 54\,806\,532 & 698 & 0 \\
\bottomrule
\end{tabular}
\end{table}

\topic{Computational results.}
We used the program \texttt{verify\_3875.g} for all the tests in this
section. Of the $3497$ multisets of exponents, $280$ satisfy
$125\mid\det B(0)$. These account for $4\,388\,890$ normalized records.
Table~\ref{tab:3875} groups the records by the number of cosets of $V$
that $D$ meets. The \texttt{boxTest} column shows how many records
remain after the rank tests.

For each of the remaining $698$ records, the function \texttt{boxTest}
established that system~\eqref{eq:bounded} has no admissible solution.
Hence the five-element left factor of an exact factorization $G=DX$
lies in a single coset of $V$. The result for the right factor follows
by inverting the factorization, since $V\lhd G$.
\end{proof}

\section{Proof of the theorem}\label{sec:proof-main}

\subsection{Nonexistence of factorizations of the specified types}

Consider either of the two groups $G=G(F,T)$ in the theorem,
where $F=\F_{p^3}$ and $p\in\{3,5\}$. In both cases
$F^\times=\F_p^\times T$, since the orders of the subgroups
$\F_p^\times$ and $T$ are relatively prime and their product is
$|F^\times|$. The lines in $V=(F,+)$ correspond to the cosets
of $\F_p^\times$ in $F^\times$, so $T$ acts transitively on the lines.

Suppose that $G=ABC$ is an exact factorization with $|A|=|C|=p$.
Consider the exact factorizations $G=A(BC)$ and $G=(AB)C$.
Apply Lemma~\ref{lem:triples} to both if $p=3$ and
Lemma~\ref{lem:five} to both if $p=5$.
It follows that each of $A$ and $C$ lies in a single coset of $V$.
Choosing $a\in A$ and $c\in C$, we obtain an exact factorization
$G=(a^{-1}A)B(Cc^{-1})$ whose outer factors are both
contained in $V$. This contradicts Proposition~\ref{prop:orbits}
and rules out factorizations of types $(3,39,3)$ and $(5,155,5)$
in the respective groups.

\subsection{Minimality of order 351}\label{sec:min}
We begin with two observations that hold for any finite group
$K$ and any prime $p\mid|K|$. If $K$ has two nonconjugate subgroups
$H,L$ of order $p$, then a set $B$ of representatives of the double cosets
$HgL$ gives an exact factorization $K=HBL$ with $|B|=|K|/p^2$,
since $H\cap gLg^{-1}=\{e\}$ for all $g\in K$ and each double coset
contains $p^2$ elements. If $K$ has an element $s$ of order $p^2$,
choose a subgroup $H$ of order $p$ and consider the right action
of $\langle s\rangle$ on the set of right cosets $H\backslash K$.
Each orbit has length $p$ or $p^2$. Partition each orbit into
consecutive blocks $Hx,Hxs,\ldots,Hxs^{p-1}$ and let $B$ consist
of one representative $x$ of the first coset in each block.
This gives an exact factorization $K=HB\{e,s,\ldots,s^{p-1}\}$.

Consequently, if $p^2\mid|K|$ and $K$ admits no factorization of type
$(p,|K|/p^2,p)$, then a Sylow $p$-subgroup $P$ of $K$ has exponent
$p$ and all subgroups of order $p$ in $K$ are conjugate.
Choose $H\le Z(P)$ of order $p$. The number of subgroups of order
$p$ in $P$ is $(|P|-1)/(p-1)$. All of them belong to the conjugacy
class of $H$ in $K$, so $|K:N_K(H)|\ge (|P|-1)/(p-1)$.
Since $P\le N_K(H)$, we obtain
\[
|K|=|P|\,|K:P|\ge |P|\,|K:N_K(H)|\ge |P|\,\frac{|P|-1}{p-1}.
\]
For $p=3$ and $|P|\ge27$, this gives $|K|\ge27\cdot13=351$.
Thus, for $|K|<351$, only the case $P\cong C_3^2$ remains.

\begin{lem}\label{lem:lift}
Let $p$ be a prime and let $H\le L\le K$ with $|H|=p$.
Suppose that all subgroups of order $p$ in $L$ are conjugate in $L$.
If $L=HDC$ is an exact factorization with $|C|=p$, then there is
an exact factorization $K=HBC$ with $B\subseteq K$ and $|B|=|K|/p^2$.
\end{lem}

\begin{proof}
Partition $K$ into double cosets with respect to the subgroups
$H$ and $L$. Let $X$ be a set of representatives of these double cosets.
For each $x\in X$, we construct a set $B_x\subseteq HxL$
such that $HxL=HB_xC$ is an exact factorization.

Fix $x\in X$. Since $|H|=p$ and $p$ is prime,
either $|x^{-1}Hx\cap L|=1$ or $|x^{-1}Hx\cap L|=p$.

\medskip
\noindent
\textbf{Case 1.} $|x^{-1}Hx\cap L|=1$.
In this case the product $HxL$ is exact.
Since the factorization $L=HDC$ is also exact,
every element of the double coset $HxL$ has a unique representation
of the form
$$
hxh'dc,
$$
where $h,h'\in H$, $d\in D$, and $c\in C$.

Put $B_x=xHD$. Then $B_x\subseteq HxL$ and
$$
HxL=H(xHD)C=HB_xC.
$$
This factorization is exact by the uniqueness of the representation
of each element of $HxL$ in the form $hxh'dc$.

\medskip
\noindent
\textbf{Case 2.} $|x^{-1}Hx\cap L|=p$.
In this case $x^{-1}Hx\le L$.
Since all subgroups of order $p$ in $L$ are conjugate in $L$,
there exists $u\in L$ such that
$$
x^{-1}Hx=uHu^{-1}.
$$
Put $y=xu$. Then $y^{-1}Hy=H$, so $Hy=yH$.
Moreover, since $x^{-1}Hx\le L$, $u\in L$, and $L=HDC$, we have
$$
HxL=xL=yL=yHDC=H(yD)C.
$$
Since $L=HDC$ is exact and $yH=Hy$, the factorization $HxL=H(yD)C$
is also exact. Thus we may take $B_x=yD$.

We have now constructed, for each $x\in X$, a set $B_x\subseteq HxL$
such that $HxL=HB_xC$ is an exact factorization.
Put $B=\bigcup_{x\in X}B_x$. Each element of $K$ belongs to a unique
double coset $HxL$ and has a unique representation there in the form
$hbc$ with $h\in H$, $b\in B_x$, and $c\in C$.
Since $HB_xC=HxL$, we obtain an exact factorization $K=HBC$.
In particular, $|B|=|K|/p^2$.
\end{proof}

Let $P\cong C_3^2$ be a Sylow $3$-subgroup of $K$ and suppose that
all subgroups of order $3$ in $K$ are conjugate.
We will show that $K$ admits an exact factorization of type $(3,|K|/9,3)$.

Let $\Omega$ be the set of the four subgroups of order $3$ in $P$.
Put $N=N_K(P)$. We first show that $N$ acts transitively on $\Omega$
by conjugation. Let $H_1,H_2\in\Omega$ and suppose that
$gH_1g^{-1}=H_2$ for some $g\in K$.
Then $P$ and $gPg^{-1}$ are Sylow $3$-subgroups of the centralizer
$C_K(H_2)$, since both are abelian and contain $H_2$.
Hence some element $c\in C_K(H_2)$ conjugates $gPg^{-1}$ to $P$.
The element $cg$ belongs to $N$ and takes $H_1$ to $H_2$.

Let $Q$ be a Sylow $2$-subgroup of $N$.
Since the stabilizer in $N$ of each point of $\Omega$ has index $4$
and $|N:Q|$ is odd, $Q$ is also transitive on $\Omega$.

Let $\varphi\colon Q\to S_4$ be the homomorphism that assigns to each
$q\in Q$ the permutation of $\Omega$ induced by conjugation by $q$.

Every transitive $2$-subgroup of $S_4$ contains a transitive subgroup
of order $4$. Thus, replacing $Q$ if necessary by the inverse image
of such a subgroup, we may assume that $|\varphi(Q)|=4$.

Put $E=C_Q(P)$. Under conjugation, each element of $\ker\varphi$
either fixes every element of $P$ or inverts every element of $P$.
To see this, it suffices to consider the images of $a$, $b$, and $ab$,
where $a,b$ generate $P$.
Thus $|\ker\varphi:E|\le 2$, so $|Q:E|=4$ or $8$.

Put $L=PQ$. Since $P$ is a normal Sylow $3$-subgroup of $L$
and $Q$ is transitive on $\Omega$, all subgroups of order $3$
in $L$ are conjugate in $L$.
The subgroup $E$ is normal in $Q$ and centralizes $P$,
so $E\trianglelefteq L$.
The group $L/E$ is the semidirect product of $PE/E\cong P$ and $Q/E$,
where $PE/E$ is a minimal normal subgroup of $L/E$ and
$C_{Q/E}(PE/E)=\{e\}$.
Moreover, $|L/E|=36$ or $72$.

It follows from the proofs of Lemmas~7.4 and~7.6 in~\cite{Kabenyuk}
that $L/E$ admits an exact factorization
$\overline H\,\overline D\,\overline C$, where $\overline H$ is
a subgroup of order $3$ and $|\overline C|=3$.

Let $\pi\colon L\to L/E$ be the natural projection. It maps $P$
isomorphically onto the unique Sylow $3$-subgroup of $L/E$,
so $\overline H=\pi(H)$ for some subgroup $H\le P$.
Put $D=\pi^{-1}(\overline D)$ and form $C$ by choosing one
representative from each coset in $\overline C$.
For any $g\in L$, the factorization of $\pi(g)$ uniquely determines
$h\in H$ and $c\in C$ such that $h^{-1}gc^{-1}\in D$.
Hence $L=HDC$ is exact. By Lemma~\ref{lem:lift}, $K$ admits
an exact factorization of type $(3,|K|/9,3)$.

This proves the minimality assertion in part~1 of the theorem.

\section{Open problems}\label{sec:Problems}

We note without proof that the group of order $351$ in
Section~\ref{sec:351} admits no factorization of type $(9,13,3)$.
The analogous question for the group of order $3875$ in
Section~\ref{sec:3875} remains open.

\begin{problem}
Let $T$ be the subgroup of order $31$ in $\F_{125}^{\times}$.
Does $G(\F_{125},T)$ admit a factorization of type $(25,31,5)$?
\end{problem}

For $p\in\{3,5,7\}$, it has been shown that every finite group $G$
with a Sylow $p$-subgroup of order $p^2$ admits a factorization
of type $(p,|G|/p^2,p)$ in which one of the outer factors is
a subgroup. For $p=5$, this result and the bound in
Section~\ref{sec:min} imply that every group of order $25m$ with
$1<m<155$ admits a factorization of type $(5,m,5)$.
Thus, for $p=5$, the order $3875$ is minimal.

The question of whether a factorization of type $(p,|G|/p^2,p)$
exists was raised in~\cite[\S~8]{Kabenyuk} for three Frobenius groups
with kernel $V=(\F_p^2,+)$. These groups are $V\rtimes S$ for $p=7$
and $V\rtimes N_H(S)$ for $p=5,11$, where $H=\operatorname{SL}(2,p)$
and $S$ is a Sylow $2$-subgroup of $H$. For all three groups,
such factorizations have been constructed with a subgroup of order $p$
as the last factor.

We omit the proofs of these results, including the proof of minimality
for $3875$, and the explicit factorizations of the three Frobenius groups.

For an arbitrary odd prime $p$, it remains open whether every finite
group $G$ with a Sylow $p$-subgroup of order $p^2$ admits a factorization
of type $(p,|G|/p^2,p)$ and whether one of the outer factors can
always be chosen to be a subgroup.
Consider in particular Frobenius groups with kernel $V=(\F_p^2,+)$.
If the complement has more than one orbit on the lines in $V$, then
by Proposition~\ref{prop:orbits} we may take two lines from distinct
orbits as the outer factors.

\begin{problem}
Let $p$ be an odd prime and let $G=V\rtimes T$ be a Frobenius group
with kernel $V=(\F_p^2,+)$. Suppose that $T$ acts transitively on the
lines in $V$. Does $G$ always admit a factorization of type $(p,|T|,p)$?
Can one of the outer factors always be chosen to be a subgroup?
\end{problem}

Now let $F=\F_{343}$ and $V=(F,+)$. Let $T$ be the subgroup of order
$171$ in $F^\times$, and put $G=G(F,T)$. This group admits an exact
factorization $G=DX$ in which the seven-element set $D$ meets two
cosets of $V$.

Indeed, choose a line $L\le V$ and put $K=T\cap\F_7^\times$.
The subgroup $K$ has order $3$ and stabilizes $L$.
If $s\in K\setminus\{e\}$, then the set $D=(L\setminus\{e\})\cup\{s\}$
contains exactly one representative of each left coset of $K$ in
$H=L\rtimes K$. Taking a set $R$ of representatives of the right
cosets of $H$ in $G$, we obtain an exact factorization $G=D(KR)$.

Since $F^\times=T\sqcup(-T)$ and multiplication by $-1$ stabilizes
every line, $T$ acts transitively on the lines. Hence, by
Proposition~\ref{prop:orbits}, in any factorization of type $(7,1197,7)$
at least one of the outer factors meets more than one coset of $V$.

\begin{problem}
Does $G(\F_{343},T)$ admit a factorization of type $(7,1197,7)$?
\end{problem}

In particular, one may ask whether one of the outer factors can be
chosen to be a subgroup. By inverting the factorization, we may assume
that this subgroup is the last factor.

\begin{problem}
Does $G(\F_{343},T)$ admit a factorization of type $(7,1197,7)$
in which the last factor is a subgroup of order $7$?
\end{problem}

In this problem we may fix the last factor in advance as $(\F_7,+)\le V$,
since all subgroups of order $7$ lie in $V$ and are conjugate in $G$.

We now consider a family of affine groups whose complements also act
transitively on the lines. Let $p$ be a prime and let $d\ge2$ be an
integer with $\gcd(d,p-1)=1$.
Put $F=\F_{p^d}$, $V=(F,+)$, and $T=\ker N$, where
$N\colon F^\times\to\F_p^\times$ is the norm map. Write
$G_{p,d}=V\rtimes T$.

On $\F_p^\times$ the norm is given by $N(a)=a^d$, so it is surjective
and $T\cap\F_p^\times=\{1\}$. Thus the order of $T$ is the number
of lines in $V$, namely $(p^d-1)/(p-1)$, and each line has trivial
stabilizer in $T$. Hence $T$ acts regularly on the lines.
For every prime $p$, we may take $d=p$. For $p=7$, the smallest
admissible value of $d$ is $5$, in which case $|T|=2801$.

By Proposition~\ref{prop:orbits}, in any exact factorization
$G_{p,d}=ABC$ with $|A|=|C|=p$, at least one of the outer
factors meets more than one coset of $V$. Indeed, if each were
contained in a single coset, we could translate both factors into $V$.
For $(p,d)=(3,3)$ and $(5,3)$, Theorem~\ref{thm:main} rules out
such factorizations.

\begin{problem}
For which odd primes $p$ and integers $d\ge2$ with $\gcd(d,p-1)=1$
does $G_{p,d}$ admit an exact factorization $G_{p,d}=ABC$
with $|A|=|C|=p$?
\end{problem}

The examples for $p=2,3,5$ suggest the following conjecture.

\begin{conj}
For every prime $p$, there exist an integer $m>1$ and a finite
group $G$ of order $p^2m$ that admits no factorization of type $(p,m,p)$.
\end{conj}

\topic{Use of AI.} The author used OpenAI tools in developing the proofs and preparing the manuscript.

\end{document}